\documentclass[12pt,a4paper]{article}
\usepackage[T1]{fontenc}
\usepackage[utf8]{inputenc}
\usepackage[english]{babel}
\usepackage{lmodern,microtype}
\usepackage[left=28mm,right=28mm,top=30mm,bottom=30mm,headheight=15pt,headsep=8mm]{geometry}
\usepackage{amsmath,amssymb,amsthm}
\usepackage{setspace,titlesec,fancyhdr,needspace}
\usepackage[hidelinks,hyperfootnotes=false,pdfencoding=auto]{hyperref}
\hypersetup{pdftitle={The inverse problem for conserved tensors on Ricci-flat manifolds},
 pdfsubject={A circulation obstruction on a disc of vacuum solutions},
 pdfkeywords={Takens' problem, inverse problem, natural tensors, Ricci-flat metrics, K3 surfaces, Helmholtz conditions},
 pdfdisplaydoctitle=true,bookmarksnumbered=true}
\titleformat{\section}{\normalfont\large\scshape\centering}{\thesection.}{.6em}{}
\titlespacing*{\section}{0pt}{1.5\baselineskip}{.65\baselineskip}
\titleformat{\paragraph}[runin]{\normalfont\bfseries}{}{0pt}{}
\titlespacing*{\paragraph}{0pt}{.8\baselineskip}{.5em}
\newtheorem{theorem}{Theorem}[section]
\newtheorem{lemma}[theorem]{Lemma}
\newtheorem{proposition}[theorem]{Proposition}
\DeclareMathOperator{\tr}{tr}
\newcommand{\M}{\mathcal M}
\theoremstyle{remark}
\newtheorem{remark}[theorem]{Remark}
\numberwithin{equation}{section}
\newcommand{\R}{\mathbb R}
\newcommand{\C}{\mathbb C}
\newcommand{\dd}{\mathrm d}
\newcommand{\dV}{\mathrm dV}
\newcommand{\A}{\mathcal A}
\newcommand{\B}{\mathcal B}
\newcommand{\Lie}{\mathcal L}
\newcommand{\ip}[2]{\langle #1,#2\rangle}
\DeclareMathOperator{\Ric}{Ric}
\DeclareMathOperator{\Rm}{Rm}
\DeclareMathOperator{\Div}{div}
\DeclareMathOperator{\im}{im}

\newcommand{\paperauthors}{A.~Navarro Garmendia and J.~Navarro Garmendia}
\newcommand{\paperaffiliations}{}
\newcommand{\papertitle}{The inverse problem for conserved tensors\\[.12em]
                         on Ricci-flat manifolds}
\title{\papertitle}
\author{\paperauthors}
\date{}
\hypersetup{pdfauthor={\paperauthors}}

\begin{document}
\thispagestyle{plain}
\begin{center}
  {\Large\scshape\papertitle\par}
  \ifx\paperauthors\empty\else
    \vspace{.65em}{\normalsize\paperauthors\par}
  \fi
  \ifx\paperaffiliations\empty\else
    \vspace{.4em}{\small\paperaffiliations\par}
  \fi
\end{center}

\begin{abstract}
We answer a version of Takens' problem for Ricci-flat metrics in
the negative. In dimension four the restriction of an identically
conserved natural symmetric two-tensor to Ricci-flat metrics need
not admit a natural locally variational extension. The same homogeneous
polynomial example works in every signature, even for extensions
defined only near the jets of flat metrics. On the moduli space of
Ricci-flat K3 metrics, the obstruction to first-order solvability
of the corrected Einstein equation is a one-form with nonzero
circulation. The proof selects six curvature contractions nonconstructively.
\end{abstract}
\begingroup
\renewcommand{\thefootnote}{}
\endgroup
\setcounter{footnote}{0}

\section{Introduction}

In dimension four let $G$ be the Einstein tensor and $T$ a natural
symmetric two-tensor with $\nabla^iT(g)_{ij}=0$ for every metric.
A formal solution $g=g_0+\lambda h+O(\lambda^2)$ of
$G(g)+\lambda T(g)=0$ requires
\begin{equation}\label{eq:first}
             \Ric_{g_0}=0,\qquad DG_{g_0}[h]=-T(g_0).
\end{equation}
Can a locally variational tensor $S$ give the same first-order
source on every vacuum background, that is,
\begin{equation}\label{eq:agreement}
                   S(g)=T(g)\qquad\text{whenever }\Ric_g=0\,?
\end{equation}

The metric case of Takens' problem \cite{DP,Takens} asks whether
every such $T$ is locally variational. This converse to Noether's
second theorem holds through order three \cite[Theorem~1]{AP}.
We answered it in the negative in our preprint \cite{NN}. Our earlier
example vanishes on metrics of constant scalar curvature, so it
satisfies \eqref{eq:agreement} with $S=0$.

In dimension four we now prove more. For our new $T$, no
natural locally variational $S$ satisfies \eqref{eq:agreement},
even though equality is required only on Ricci-flat metrics. In dimensions two and
three Ricci-flat metrics are flat, so naturality forces $T$ there to
be a multiple of $g$, obtained by varying a multiple of the volume density.

On a K3 surface, pairing $T$ with vacuum deformations gives a one-form
whose vanishing at $g_0$ is equivalent to global solvability of
\eqref{eq:first}. A variational representative would make it closed.
We exhibit nonzero circulation around a disc of unit-volume vacua.

\Needspace{10\baselineskip}
We consider smooth symmetric covariant two-tensors of arbitrary
finite differential order. Naturality means equivariance under all
local diffeomorphisms, including orientation-reversing ones. A tensor
is \emph{polynomial} if it is a sum of contractions of $g,g^{-1}$,
curvature and its covariant derivatives. Its weight is $w$ if
$T(c^2g)=c^wT(g)$ for $c>0$. We call $S$ \emph{locally variational}
if the density $\mathfrak S(g)^{ij}=g^{ia}g^{jb}S(g)_{ab}\,\dV_g$
is locally in jet space the Euler--Lagrange expression of a finite-order
Lagrangian density. Variations are unrestricted.

\begin{theorem}\label{th:main}
In dimension four there exists a homogeneous polynomial natural
tensor $T$, conserved on all metrics, with the following properties.
\begin{enumerate}
\setlength{\itemsep}{2pt}
\item[(i)] On a K3 surface there is a smooth disc of unit-volume
Ricci-flat Riemannian metrics such that no locally variational $S$
defined on an open neighbourhood of the jets of the whole disc
agrees with $T$ along its boundary. Here $S$ need not be natural.
\item[(ii)] In every signature, the same $T$ admits no natural locally
variational $S$ satisfying \eqref{eq:agreement}. This holds even
if $S$ is defined only on an invariant open set of $k$-jets containing
all flat jets and agreement is required only on Ricci-flat germs
whose $k$-jets lie in that set.
\end{enumerate}
\end{theorem}

Here $k$ is any common jet order large enough for both operators.
Part~(ii) also excludes competitors natural only under
orientation-preserving maps. Averaging over the two
orientations on the intersection of their domains preserves local
variationality and agreement with $T$, and restores full naturality.
Smoothness at flat jets matters. The argument leaves open Lorentzian
extensions defined only on generic jets.

\paragraph{Metric redefinitions.}
Replacing $g$ by $g+\lambda A(g)$ adds $DG_g[A(g)]$ to the correction.
The obstruction in~(ii) persists for any smooth natural symmetric
tensor $A$ of finite order defined on an invariant neighbourhood of flat jets.
Indeed, on $G=0$ the variation of $\ip{G}{A}_g\,\dV_g$ represents
$DG_g[A]$. Only the variation of $G$ survives, and $DG_g$ is formally
self-adjoint there by the Einstein--Hilbert action. Subtracting this variation from any variational representative
of the new correction would give one for $T$.

\section{The obstruction on the space of vacua}\label{sec:construction}

On a closed four-manifold $X$ consider a smooth family $b\mapsto g_b$
of metrics over a parameter manifold $B$. Put
\[
  \A^S_g(h)=\int_X\ip{S(g)}{h}_g\,\dV_g,
  \qquad \alpha^S_b(\xi)=\A^S_{g_b}(\partial_\xi g_b).
\]
For commuting fields $\xi,\zeta$ set $g=g_b$, $h=\partial_\xi g_b$
and $k=\partial_\zeta g_b$. Mixed derivatives cancel, giving
\begin{equation}\label{eq:curl}
  (\dd\alpha^S)_b(\xi,\zeta)=
    \int_X\big(k_{ij}D\mathfrak S_g[h]^{ij}
                      -h_{ij}D\mathfrak S_g[k]^{ij}\big).
\end{equation}
For a locally variational $S$, commuting compactly supported
variations in coordinate balls gives the Helmholtz identity
$D\mathfrak S_g=(D\mathfrak S_g)^*$ \cite{AP}. This identity alone makes
\eqref{eq:curl} zero by integration by parts. Thus, for a closed
disc $B$ with oriented boundary $g_t$, $t\in S^1=\R/\mathbb Z$,
\begin{equation}\label{eq:period}
       \oint_{\partial B}\alpha^S
       =\int_0^1\A^S_{g_t}(\dot g_t)\,\dd t=0 .
\end{equation}
The identity is needed throughout the disc, although only boundary
values enter the integral.

Now let $X$ be the smooth manifold underlying a K3 surface.
Let $\M$ be the space of Ricci-flat Riemannian metrics with trivial
isometry group modulo diffeomorphisms. We retain the scaling direction.
For a natural conserved $T$ the pairing is diffeomorphism invariant
and annihilates Lie derivatives by integration by parts. Hence
\[
             (a_T)_{[g]}([k])=\int_X\ip{T(g)}{k}_g\,\dV_g
\]
defines a one-form on $\M$ depending only on the vacuum values of $T$.
It pulls back to $\alpha^T$ on any family representing points of $\M$.

\begin{proposition}\label{prop:obstruction}
At $[g]\in\M$ the equation $DG_g[h]=-T(g)$ has a global solution
if and only if $(a_T)_{[g]}=0$. Adding $DG_g[A]$ to the source
does not change this form. A locally variational representative on
vacua makes $a_T$ closed. If $T$ has weight $w\ne-2$, closedness
implies
\begin{equation}\label{eq:potential}
       a_T=\dd\left(\frac{2}{w+2}\int_X\tr_g T(g)\,\dV_g\right).
\end{equation}
\end{proposition}

\begin{proof}
For any smooth symmetric tensor $A$ and vacuum deformation $k$,
self-adjointness at $G=0$ gives
\[
  \int_X\ip{DG_g[A]}{k}_g\,\dV_g=\int_X\ip{A}{DG_g[k]}_g\,\dV_g=0 .
\]
This proves invariance and, taking $A=h$, necessity.

For sufficiency set $\delta=-\Div_g$,
$\beta=\delta+\frac12\dd\tr_g$ and $L=2(DG_g+\beta^*\beta)$.
This self-adjoint operator is elliptic. Its principal symbol is
$|\xi|^2$ times trace reversal $h\mapsto h-\frac12(\tr_g h)g$.
The linearised Bianchi identity gives $\delta DG_g=0$. Since
$\beta^*\xi=\delta^*\xi+\tfrac12(\delta\xi)g$ for a one-form $\xi$,
commuting derivatives at $\Ric_g=0$ gives
\[
       \delta L=2\delta\beta^*\beta=\nabla^*\nabla\beta .
\]
Since $b_1(X)=0$, there are no parallel one-forms. Thus $Lk=0$
implies $\beta k=0$ and $DG_g[k]=0$, equivalently $D\Ric_g[k]=0$
in this gauge. These deformations integrate because the K3 metric
is hyperk\"ahler and admits parallel spinors \cite[proof of Corollary~5]{AKWW}.
Hence $(a_T)_{[g]}=0$ gives
$T(g)\perp\ker L$. Solve $Lh=-2T(g)$ by the Fredholm alternative.
Applying $\delta$ gives $\nabla^*\nabla\beta h=0$, so $\beta h=0$
and $DG_g[h]=-T(g)$.

Closedness follows from \eqref{eq:curl} on local families. An invariant
action representing $T$ on vacua restricts to a potential on $\M$.
For $E_g=2g$, scaling the pairing gives $\Lie_E a_T=(w+2)a_T$.
Cartan's formula now yields \eqref{eq:potential}.
\end{proof}

\Needspace{12\baselineskip}
\section{A conserved tensor with nonzero circulation}\label{sec:loop}

A \emph{scalar contraction} is a complete contraction of a tensor
product of $\nabla^j\Rm$ using $g^{-1}$, allowing the constant $1$.
Given five such scalars $F=(v,u_1,\ldots,u_4)$, write $P_Fh=DF_g[h]$,
$\dd_X$ for spatial differentiation and
$\omega_g=\dd_Xu_1\wedge\cdots\wedge\dd_Xu_4$. For a sixth scalar
contraction $f$ put
\begin{align}
 \Theta_g(h)(Y_1,\ldots,Y_4)&=
       \det\big(P_Fh,\dd_XF(Y_1),\ldots,\dd_XF(Y_4)\big),\label{eq:det}\\
 \B_g(h)&=\ip{\omega_g}{\Theta_g(h)}_g,\qquad
       T_f(g)=\B_g^*\big(f(g)\big).\label{eq:tensor}
\end{align}
The pairing on four-forms is full contraction divided by $4!$.
The formal adjoint uses the metric pairings and volume density, so
\begin{equation}\label{eq:adjoint}
       \A^{T_f}_g(h)=\int_X f(g)\,\B_g(h)\,\dV_g .
\end{equation}
In a local orientation write $\omega_g=J\,\mathrm{vol}_g$ and
define $J_i$ by replacing $\dd_Xu_i$ with $\dd_Xv$. Expansion along
the first column gives
\[
 T_f=\varepsilon\left(P_v^*(fJ^2)-\sum_iP_{u_i}^*(fJJ_i)\right),
 \qquad \varepsilon=\operatorname{sgn}\det g .
\]
The products are orientation independent. For $f=1$ this recovers
the construction of \cite[Sec.~2]{NN} up to the signature sign.

Naturality gives $P_F(\Lie_Yg)=\dd_XF(Y)$. All five columns in
\eqref{eq:det} then belong to $\im\dd_XF$, so $\B_g(\Lie_Yg)=0$.
For $Y$ supported in a coordinate ball $U$,
\[
          0=\A^{T_f}_g(\Lie_Yg)
            =-2\int_U (\Div_g T_f)(Y)\,\dV_g .
\]
Thus $T_f$ is conserved. Naturality follows from \eqref{eq:adjoint}
by change of variables. A nontrivial Killing field on a connected
manifold annihilates each $u_i$ and is nonzero on a dense open set.
Then $\omega_g=0$ identically, so $\B_g=0$ and $T_f=0$.

The connection variation contracts $g^{-1}$ with $\nabla h$ and
the curvature variation differentiates it. Hence $f\B_g(h)$ is
a sum of contractions of $g,g^{-1},\nabla^j\Rm,\nabla^j h$.
Integration by parts therefore gives a polynomial tensor. Under $(g,h)\mapsto(c^2g,c^2h)$ each variation
scales like its scalar. Pairing four-forms uses four inverse metrics,
so comparing weights in \eqref{eq:adjoint} gives
\begin{equation}\label{eq:weight}
           w(T_f)=w(f)+w(v)+2\sum_{i=1}^4 w(u_i)-6 .
\end{equation}

Each scalar has nonpositive even weight. Hence $2-w(T_f)$ is a
positive integer, the total derivative count in each metric monomial.

The choice of contractions will depend on a disc of K3 metrics.
Five detect motion along its boundary and the sixth prevents
cancellation in the integral.

\Needspace{8\baselineskip}
\begin{lemma}\label{lem:disc}
On the K3 manifold $X$ there is a smooth disc $B$ of pairwise
non-isometric unit-volume Ricci-flat metrics with trivial isometry
group.
\end{lemma}

\begin{proof}
Put $\Lambda=H^2(X;\mathbb Z)$. Modulo diffeomorphisms acting
trivially on $\Lambda$, the unit-volume Ricci-flat metrics form a
smooth marked space. Local slices give jointly smooth representatives
on $X$ by pulling back the tautological fibre metric
\cite[Sec.~3, proof of Lemma~3.1]{Baraglia}.

Metric Torelli identifies this space homeomorphically with the
positive three-planes in $\Lambda_\R$ perpendicular to no class of
square $-2$, via the self-dual harmonic forms \cite[Ch.~12.K]{Besse}.
This open set has dimension $3\cdot19=57$. Diffeomorphisms act through
$\mathrm O^+(\Lambda)$, preserving the orientation of positive
three-planes. The isometry group is the stabiliser of the plane
\cite[Prop.~2.1 and Cor.~2.2]{FL}.

The action of $\mathrm O^+(\Lambda)$ is proper by discreteness
and compactness of the real stabilisers. An element fixing every
positive three-plane preserves each positive line by intersection,
hence is $\pm I$, with $-I$ excluded by orientation. The nonidentity
fixed sets are thus countably many proper analytic subsets. Baire's
theorem gives a plane with trivial stabiliser. It belongs to the
period image since each excluded plane is fixed by a root reflection.
Properness gives a neighbourhood disjoint from all nontrivial
translates. A small smoothly embedded closed disc in its preimage
in the marked space gives the required family.
\end{proof}

\Needspace{12\baselineskip}
\begin{lemma}\label{lem:separate}
For the boundary loop $g_t$ of Lemma~\ref{lem:disc}, the scalar
contractions $(t,x)\mapsto I(g_t)(x)$ separate the
points of $S^1\times X$. Five of them have independent differentials
at some point.
\end{lemma}

\begin{proof}
Suppose all contractions agree at two points. For each $k$ the
tuples $(\Rm,\ldots,\nabla^k\Rm)$ in orthonormal frames lie in the
same $\mathrm O(4)$-orbit. Indeed invariant polynomials separate
compact group orbits by polynomial approximation and averaging,
and are generated here by contractions \cite{Weyl}. The sets of
matching frame changes are nested nonempty compact sets, so one
linear isometry matches all derivatives.

By analyticity in normal coordinates \cite[Theorem~5.2]{DK},
curvature in parallel frames along corresponding radial geodesics
agrees near the origin by equality of Taylor series. The Jacobi
equation identifies the metrics there. This local isometry extends
globally by completeness, simple connectivity and analyticity
\cite[Ch.~VI, Cor.~6.4]{KN}. Lemma~\ref{lem:disc} forces the points
to coincide.

Maximise differential rank over all finite lists and all points.
A maximal minor stays nonzero nearby. Every other contraction has
differential in the span there, hence is constant on connected local
fibres of the list. Separation forces point fibres, so the constant
rank theorem gives rank five.
\end{proof}

At least three scalars must involve curvature derivatives. The
hyperk\"ahler triple \cite[Sec.~3]{Baraglia} gives a parallel frame
of $\Lambda^+$ in the orientation with $b^+=3$, so $W^+=0$.
Curvature alone reduces to $W^-$, a trace-free symmetric $3\times3$
matrix with only two independent eigenvalues.

\paragraph{Nonzero circulation.}
Of the five independent differentials in Lemma~\ref{lem:separate},
four restrict to a basis of $T_x^*X$ at the chosen point $(t,x)$.
Call their scalars $u_1,\ldots,u_4$
and the remaining one $v$. Since $P_F\dot g_t=\partial_t F$,
\eqref{eq:det} gives on $S^1\times X$
\begin{equation}\label{eq:jacobian}
       \dd t\wedge\Theta_{g_t}(\dot g_t)
          =\dd v\wedge\dd u_1\wedge\cdots\wedge\dd u_4 .
\end{equation}
At the chosen point $\Theta_{g_t}(\dot g_t)$ and $\omega_{g_t}$
are both nonzero in the one-dimensional space
of spatial four-forms. Hence
$H(t,x)=\B_{g_t}(\dot g_t)(x)$ is nonzero there. In the coordinates
$u=(u_1,\ldots,u_4)$ this reads $H=|\omega_{g_t}|^2\,\partial_t v|_u$.

With $\dd\mu=\dd t\,\dV_{g_t}$, formula \eqref{eq:adjoint} gives
\begin{equation}\label{eq:pairing}
         \oint_{\partial B}a_{T_f}
             =\int_{S^1\times X} f(g_t)(x)\,H(t,x)\,\dd\mu .
\end{equation}
Products of contractions are contractions, so their span is a unital
algebra. By Lemma~\ref{lem:separate} and Stone--Weierstrass it is
uniformly dense in $C(S^1\times X)$. If \eqref{eq:pairing} vanished
for each $f$, it would vanish with $H$ in place of $f$, contradicting
$\int H^2\,\dd\mu>0$.

Fix one contraction $f$ giving nonzero circulation. Then $T=T_f$ is
homogeneous by \eqref{eq:weight}. Agreement along the boundary with
an $S$ locally variational near the disc contradicts \eqref{eq:period},
proving Theorem~\ref{th:main}(i). Thus $\dd a_T\ne0$ somewhere on
the disc by Stokes' theorem. At some boundary point $a_T\ne0$,
so \eqref{eq:first} has no global solution there by
Proposition~\ref{prop:obstruction}.

\section{Vacuum jets, signature and scaling}\label{sec:signature}

Call a tensor \emph{universal rational} if in every signature its
components are given by the same polynomials in the metric and its
coordinate derivatives divided by a power of $\det g$.

\begin{lemma}\label{lem:vacuum}
If a universal rational tensor $Q$ vanishes
on all local analytic Ricci-flat metrics of one signature, it
vanishes on all Ricci-flat metrics of every signature.
\end{lemma}

\begin{proof}
Write $g_j$ for the array of derivatives of order $j$ at the origin
and fix $g_0=\eta$. Every first jet is realised by a flat metric in suitable coordinates. At order $j\ge2$,
differentiating $\Ric_g=0$ exactly $j-2$ times gives
$A_jg_j=b_j(g_1,\ldots,g_{j-1})$ with $A_j$ constant and $b_j$
polynomial. Fix a linear right inverse $L_j$ on $\im A_j$. Whenever
consistent, the lifts are
\[
                g_j=L_j b_j+z_j,\qquad z_j\in\ker A_j .
\]
For positive definite $\eta$, consistency holds at every step
\cite[Theorem~4.1]{Gasqui}. Inductively $b_j\bmod\im A_j$ is a
polynomial in the preceding free parameters and therefore vanishes
also over $\C$. Thus every complex vacuum jet over $\eta$ lifts.
Complex congruence carries this property to every nondegenerate
metric value. For real data take the real part of the lift.

\Needspace{5\baselineskip}
The symbols $A_j$ have constant rank by the same congruence, so the
successive projections are locally affine bundles. This gives
formal integrability in every signature. By \cite[Theorem~9.1]{Goldschmidt}
each prescribed real vacuum $k$-jet is realised at the origin by
an analytic Ricci-flat metric on a neighbourhood (see also \cite{Kru}).

Fix $\eta$ of the stated signature. The denominator of $Q$ is now
constant, so $Q$ is polynomial in $g_1,z_2,\ldots,z_k$. It vanishes
on all real parameters, hence on all complex ones, which exhaust
the complex vacuum jets over $\eta$. Equivariance extends to complex
linear changes of coordinates by clearing denominators and Zariski
density. Complex congruence gives the claim.
\end{proof}

In particular $T$ is nonzero on some analytic vacuum germ of every
signature, since otherwise it would vanish on the K3 loop.

\Needspace{10\baselineskip}
\begin{proof}[Proof of Theorem~\ref{th:main}(ii)]
Suppose $S$ exists in some signature. For $r>0$ put
$m_r(g)=r^{-2}g$ and $S_r(g)=r^2S(m_r(g))$ where defined.
Each $S_r$ is natural and satisfies the Helmholtz conditions since
$\A^{S_r}=r^4m_r^*\A^S$ in dimension four, also for compactly
supported variations in a ball.

\emph{Extracting a coefficient.}
Pullback by $y\mapsto ry$ in centred coordinates gives
\[
 S_r(g)(0)=S\big(g_{ij}(ry)\,\dd y^i\dd y^j\big)(0)
          =S(g_0,rg_1,\ldots,r^kg_k).
\]
At $r=0$ the displayed jet is flat. Openness gives a product
neighbourhood of each $(0,j^kg)$ on which the right side is smooth.
Invariance gives the equality there for $r>0$.

Let $U$ be the Taylor coefficient of $S_r$ at $r=0$ of degree
$N=2-w(T)$, a positive integer by \eqref{eq:weight}.
For two jets related by a coordinate change, naturality of $S_r$
holds for all sufficiently small $r>0$. Comparing coefficients
gives naturality of $U$. The Helmholtz identities are linear in the
raised density and joint smoothness allows their jet derivatives
to commute with coefficient extraction. Hence $U$ satisfies them.
On Ricci-flat germs constant rescaling preserves the vacuum
equation, so for small $r>0$,
\begin{equation}\label{eq:transfer}
                S_r(g)=r^N T(g),\qquad U(g)=T(g).
\end{equation}

\Needspace{6\baselineskip}
\emph{Transferring the identities.}
Taylor expansion makes $U$ a polynomial in $g_1,\ldots,g_k$ of
weighted degree $N$ (weight $j$ for $g_j$), with coefficients smooth
in $g_0$. At $g_0=\eta$ it is $\mathrm O(\eta)$-equivariant.
Polarisation and the orthogonal invariant theorem \cite{Weyl} express
it by contractions with $\eta$ and $\eta^{-1}$. This holds also in
indefinite signature by Zariski density of the real orthogonal group
in its complexification. Transporting the contractions by a linear
isometry replaces $\eta,\eta^{-1}$ by $g_0,g_0^{-1}$ and leaves their
numerical coefficients unchanged. This gives a universal rational
expression. Its coordinate transformation law, after clearing
denominators, is polynomial and holds on an open set of jets, hence
in every signature.

\Needspace{8\baselineskip}
Likewise the coefficients of
$D\mathfrak U-(D\mathfrak U)^*$ divided by $\dV_g$ are rational in
jets through order $2k$, since
$\partial_i\log\sqrt{|\det g|}=\tfrac12g^{ab}\partial_i g_{ab}$.
They vanish on all jets of the original signature and therefore
on Riemannian jets. Finally $U-T$ is universal rational and vanishes
on analytic vacuum germs of the original signature by
\eqref{eq:transfer}. Lemma~\ref{lem:vacuum} transfers this equality
to the K3 disc. Thus $U$ has the nonzero circulation of $T$.
This contradicts \eqref{eq:period}, which uses only the Helmholtz identity.
\end{proof}

\begin{remark}[Differential order]
Our approximation gives no order bound. We announce that
Theorem~\ref{th:main}(ii) also holds with a tensor of order at most
seven. The proof uses a family of varying volume and is deferred
to a separate paper.
\end{remark}

\begingroup
\footnotesize
\setstretch{1.02}
\phantomsection

\endgroup

\end{document}